\documentclass[12pt]{article}
\usepackage[utf8]{inputenc}
\usepackage[T1]{fontenc}
\usepackage[english]{babel}
\usepackage{indentfirst}
\usepackage{latexsym}
\usepackage[colorlinks=true, bookmarksnumbered=true, bookmarksopen=true,
bookmarksopenlevel=3, pdfstartview=FitH, linkcolor=black, pdfmenubar=true,
pdftoolbar=true, bookmarks=true,citecolor=black, urlcolor=black,
filecolor=black,menucolor=black,plainpages=false,pdfpagelabels]{hyperref}
\usepackage[lmargin=2cm,tmargin=2cm,bmargin=2cm,rmargin=2cm]{geometry}
\usepackage{amsbsy, amsmath,amsfonts,amssymb,amsthm}
\usepackage{times}
\usepackage{graphicx}
\usepackage{tikz}
\usetikzlibrary{arrows.meta,decorations.pathreplacing,calc}
\usepackage{booktabs}
\usepackage{placeins}
\usepackage{xcolor}
\newcommand{\N}{\mathbb{N}}
\newcommand{\C}{\mathbb{C}}

\newtheorem{theorem}{Theorem}[section]
\newtheorem{definition}[theorem]{Definition}
\newtheorem{proposition}[theorem]{Proposition}
\newtheorem{corollary}[theorem]{Corollary}
\newtheorem{lemma}[theorem]{Lemma}
\newtheorem{remark}[theorem]{Remark}
\newtheorem{example}[theorem]{Example}
\numberwithin{equation}{section}

\begin{document}
	\title{Linear dynamics on non-metrizable locally convex spaces}
	\author{Blas M. Caraballo, Vin\'icius V. F\'avaro\thanks{The second named author is supported by FAPEMIG Grant APQ-02622-26.}\, and João V. A. Pinto\thanks{The third named author was financed in part by the Fundação Carlos Chagas Filho de Amparo à Pesquisa do Estado do Rio de Janeiro (FAPERJ) – Brazil - `Nota 10' Doctoral Fellowship.}}

	\date{}
	\maketitle
	
%
%

	\begin{abstract}
In contrast to the classical case of several complex variables, no convolution operator on the space $\mathcal H(\mathbb C^{\mathbb N})$ of entire functions of infinitely many complex variables is cyclic or $n$-supercyclic, although every non-trivial convolution operator on this space is mixing and Li--Yorke chaotic.
In this work, we show that these operators are also chaotic, in the sense of Devaney, and distributionally chaotic. We also study the hypercyclic operator constructed by Bonet, Frerick, Peris and Wengenroth on the space of test functions, and we show that it is distributionally chaotic, although it is neither mixing nor chaotic. Other examples on non-metrizable spaces are discussed, which illustrate how the relations between these notions change outside the class of Fr\'echet spaces.
\end{abstract}
	
\section{Introduction}
In the last decades, the dynamics of continuous linear operators (in short, operators) on topological vector spaces has been intensively studied (see \cite{BM2009,GEP} and the references therein). Most of the theory is developed for operators on Fr\'echet spaces, where the Baire category theorem is available. For instance, by the Birkhoff Transitivity Theorem, an operator on a separable Fr\'echet space is hypercyclic if and only if it is topologically transitive. Outside this setting, some of these notions are no longer equivalent, and some of them are not even comparable. Hypercyclic and transitive operators on topological vector spaces that are not Fr\'echet spaces have been considered, for instance, in \cite{BFWP2005,BP1998,shkarin2012}. In this work, one of our interests is to study Devaney chaos and distributional chaos for operators on  complete non-metrizable locally convex spaces.

A classical result due to Godefroy and Shapiro \cite{godefroy} states that every non-trivial convolution operator on the space $\mathcal H(\mathbb C^n)$, for $n\in\N$, is chaotic. Moreover, Bonilla and Grosse-Erdmann \cite{BGE2006} showed that these operators are even frequently hypercyclic. Several results about the dynamics of convolution operators, and of other operators, on spaces of entire functions have appeared in the last decades; see, for instance, \cite{AB1999,BBFJ2013,CF-IEOT,CDM2007,FM2018,GS1987,MPS2014}. In sharp contrast with the results of Godefroy and Shapiro \cite{godefroy}, Fávaro and Mujica \cite{FM2016} proved that no convolution operator on the space $\mathcal H(\mathbb C^{\mathbb N})$ of entire functions of infinitely many complex variables is hypercyclic. Later, in  \cite{CF-Bull_France} the first two authors of this text proved that no convolution operator on $\mathcal H(\mathbb C^{\mathbb N})$ is cyclic or $n$-supercyclic, although every non-trivial convolution operator on $\mathcal H(\mathbb C^{\mathbb N})$ is mixing and Li--Yorke chaotic. Recall that $\mathcal H(\mathbb C^{\mathbb N})$, endowed with any of its usual topologies, is a complete, separable and non-metrizable locally convex space. Based on these facts, the following question arises:

\medskip

\noindent\emph{Are non-trivial convolution operators on $\mathcal H(\mathbb C^{\mathbb N})$ chaotic? Are they distributionally chaotic?}

\medskip

Recall that an operator on a Fr\'echet space is chaotic if it is hypercyclic and it has a dense set of periodic points. For operators on an arbitrary topological vector space, Bonet \cite{bonet} replaced hypercyclicity by topological transitivity in this definition, and asked whether chaotic operators on complete separable locally convex spaces must be hypercyclic. Grosse-Erdmann's example, recorded in \cite{bonet}, shows that the answer is negative. We will show that every non-trivial convolution operator on $\mathcal H(\mathbb C^{\mathbb N})$ is chaotic (Theorem~\ref{chaos}), which provides a natural family of chaotic operators that are not hypercyclic. As consequences, these operators are chain recurrent, and they are not (positively) topologically expansive (Corollaries~\ref{cor:chain} and \ref{cor:exp}).

The notion of Li--Yorke chaos was introduced by Li and Yorke in \cite{16} in the context of continuous self-maps of a compact interval. Later, Schweizer and Smítal introduced in \cite{23} a stronger notion of this chaos, namely, distributional chaos, in the same setting. Both notions were subsequently investigated in the more general context of continuous self-maps of metric spaces. In the classical works \cite{Nilson0,BBMP2015}, these notions were investigated in the context of operators on Fr\'echet spaces. Since these definitions depend on a metric, they do not make sense, {\it a priori}, for operators on $\mathcal{H}(\mathbb{C}^{\mathbb{N}})$. As in \cite{CF-Bull_France}, where Li--Yorke chaos was considered according to the more general definition introduced by Arai \cite{arai2017devaney}, we formulate distributional chaos directly in terms of neighborhoods of zero and natural densities of sets of iterates. Using this definition, we prove that every non-trivial convolution operator on $\mathcal H(\mathbb C^{\mathbb N})$ is distributionally chaotic (Theorem~\ref{infinite_dc}).

It is natural to ask how these notions are related for operators on non-metrizable spaces. In this direction, we study the hypercyclic operator $T$ constructed by Bonet, Frerick, Peris and Wengenroth \cite{BFWP2005} on the space $\mathcal D(\Omega)$ of test functions, which is a complete non-metrizable locally convex space. We show that $T$ is not mixing and it has no non-zero periodic points, so it is not chaotic, but it is distributionally chaotic (Propositions~\ref{prop:bfwp_nonmix} and \ref{prop:bfwp_noper} and Theorem~\ref{thm:bfwp_dc}). We also revisit the examples of Grosse-Erdmann, Bonet and Peris considered in \cite{CF-Bull_France}. The relations between the notions considered in this paper are summarized in Figure~\ref{fig:implications} and Table~\ref{tab:examples}.

We also consider two further notions, namely chain recurrence and (positive) topological expansivity, the latter having been studied for operators on locally convex spaces in \cite{BCDFP}. We observe that every topologically transitive operator on a Hausdorff topological vector space is chain recurrent (Proposition~\ref{rmkttcc}). Consequently, all the operators considered in this paper are chain recurrent. On the other hand, each of them admits a non-zero vector with bounded orbit, and so none of them is positively topologically expansive.

The paper is organized as follows. In Section~2, we recall some results about the space $\mathcal H(\mathbb C^{\mathbb N})$ and its convolution operators, and the notions of linear dynamics considered in this paper; in particular, we introduce distributional chaos for operators on topological vector spaces. In Section~3, we prove that every non-trivial convolution operator on $\mathcal H(\mathbb C^{\mathbb N})$ is chaotic and distributionally chaotic, and we discuss chain recurrence and expansivity. Finally, in Section~4, we study the operator of Bonet, Frerick, Peris and Wengenroth and other examples on non-metrizable spaces.

\section{Preliminaries}

In this section, we fix the notation and recall the notions of linear dynamics considered in this paper.

\subsection{The space $\mathcal{H}(\C^\N)$ and its convolution operators}
We recall some facts about the space $\mathcal{H}(\C^\N)$ and its convolution operators. For details and proofs we refer the reader to \cite[Section 2.1]{CF-Bull_France} and to \cite{ansemil1979topological,barroso1979some,dineen2012complex}.

We denote by $\mathcal{H}(\C^\N)$ the complex vector space of all entire functions $f\colon\C^\N\to\C$, where $\C^\N=\prod_{n=1}^\infty\C$ is endowed with the product topology. We consider on $\mathcal{H}(\C^\N)$ either the compact-open topology $\tau_0$ or its associated bornological topology $\tau_\delta$, and we write $\tau$ to denote any of them. With both topologies, $\mathcal{H}(\C^\N)$ is a complete, separable and non-metrizable locally convex space (see \cite{CF-Bull_France,dineen2012complex}). By \cite[Proposition 1.3]{ansemil1979topological}, the topology $\tau_\delta$, which was introduced independently by Nachbin \cite{nachbin1970espaces} and Coeuré \cite{coeure1970fonctions}, is the inductive limit topology of the Fréchet spaces $\mathcal{H}(\C^n)$, $n\in\N$, endowed with the compact-open topology.

For each $n\in\N$, let $J_n\colon\C^n\to\C^\N$ and $\pi_n\colon\C^\N\to\C^n$ be the canonical inclusion and the canonical projection, and consider the continuous linear maps
\[J_n^*\colon f\in\mathcal{H}(\C^\N)\mapsto f\circ J_n\in\mathcal{H}(\C^n),\qquad \pi_n^*\colon f_n\in\mathcal{H}(\C^n)\mapsto f_n\circ \pi_n\in\mathcal{H}(\C^\N).\]
Since $\pi_n\circ J_n=Id_{\C^n}$, we have
\begin{equation}\label{complemented}
J_n^*\circ\pi_n^*=Id_{\mathcal{H}(\C^n)},\quad n\in\N.
\end{equation}
Hence $\pi_n^*$ is a topological isomorphism from $\mathcal{H}(\C^n)$ onto the closed complemented subspace $\pi_n^*(\mathcal{H}(\C^n))$ of $(\mathcal{H}(\C^\N),\tau)$, formed by the entire functions on $\C^\N$ that depend only on the first $n$ variables. Moreover,
\begin{equation}\label{inclusao}
\pi_1^*(\mathcal{H}(\C))\subset\pi_2^*(\mathcal{H}(\C^2))\subset\cdots\subset\pi_n^*(\mathcal{H}(\C^n))\subset\cdots,
\end{equation}
and, since every entire function on $\C^\N$ depends only on finitely many variables (see \cite[p.~162]{dineen2012complex}),
\begin{equation}\label{barro}
\mathcal{H}(\C^\N)=\bigcup_{n=1}^\infty\pi_n^*(\mathcal{H}(\C^n)).
\end{equation}

For $\xi\in\C^\N$, the translation operator $\tau_\xi\colon\mathcal{H}(\C^\N)\to\mathcal{H}(\C^\N)$ is given by $(\tau_\xi f)(x)=f(x-\xi)$, and translation operators on $\mathcal{H}(\C^n)$ are defined analogously. A \emph{convolution operator} on $\mathcal{H}(\C^\N)$ is a continuous linear operator that commutes with all the translation operators $\tau_\xi$, $\xi\in\C^\N$, and convolution operators on $\mathcal{H}(\C^n)$ are defined in the same way. A convolution operator is \emph{non-trivial} if it is not a scalar multiple of the identity.

Given a convolution operator $L$ on $(\mathcal{H}(\C^\N),\tau)$ and $n\in\N$, the operator
\[L_n:=J_n^*\circ L\circ\pi_n^*\colon\mathcal{H}(\C^n)\to\mathcal{H}(\C^n)\]
is a convolution operator on $\mathcal{H}(\C^n)$, called the convolution operator associated to $L$ \cite[Lemma 2.4(a)]{CF-Bull_France}. The following lemma collects the results of \cite{CF-Bull_France} that we will use.

\begin{lemma}\label{GJD}
Let $L$ be a convolution operator on $\mathcal{H}(\C^\N)$ and let $n\in\N$.
\begin{enumerate}
\item[(a)] If $f=f_n\circ\pi_n$ with $f_n\in\mathcal{H}(\C^n)$, then $L^kf=\pi_n^*\circ J_n^*(L^kf)$ for every $k\in\N_0$.
\item[(b)] $L^k(f_n\circ\pi_n)=(L_n^kf_n)\circ\pi_n$, that is, $L^k\circ\pi_n^*=\pi_n^*\circ L_n^k$, for every $f_n\in\mathcal{H}(\C^n)$ and $k\in\N_0$.
\item[(c)] $L$ is a scalar multiple of the identity if and only if $L_m$ is a scalar multiple of the identity for every $m\in\N$, if and only if $L_m$ is a scalar multiple of the identity for infinitely many $m\in\N$.
\end{enumerate}
\end{lemma}
\begin{proof}
Parts (a) and (b) and the first equivalence in (c) follow from \cite[Lemma 2.3, Lemma 2.4 and Remark 2.5(3)]{CF-Bull_France}. The second equivalence in (c) is stated in \cite[Remark 2.5(4)]{CF-Bull_France} as a consequence of the proof of \cite[Lemma 2.4(c)]{CF-Bull_France}. For the sake of completeness, we include a short proof. It is enough to show that if $L_n=\lambda Id$ for some $n\in\N$ and $\lambda\in\C$, then $L_m=\lambda Id$ for every $m\leq n$. Let $m\leq n$ and $f_m\in\mathcal{H}(\C^m)$. By \eqref{inclusao}, there is $g_n\in\mathcal{H}(\C^n)$ with $\pi_m^*f_m=\pi_n^*g_n$. Applying (b) twice, we get
\[
\pi_m^*(L_mf_m)=L(\pi_m^*f_m)=L(\pi_n^*g_n)=\pi_n^*(L_ng_n)=\lambda\,\pi_n^*g_n=\lambda\,\pi_m^*f_m .
\]
Since $\pi_m^*$ is injective, $L_mf_m=\lambda f_m$. Hence, if $L_n$ is a scalar multiple of the identity for infinitely many $n$, then $L_m$ is a scalar multiple of the identity for every $m\in\N$, and the assertion follows from the first equivalence.
\end{proof}

In particular, part (a) says that $\pi_n^*\circ J_n^*$ acts as the identity on the orbit of $f=f_n\circ\pi_n$ under $L$.

\subsection{Notions of chaos in topological vector spaces}\label{subsec:notions}
Let $X$ be a Hausdorff topological vector space and let $T:X\to X$ be an operator. Recall that $T$ is \emph{topologically transitive} if for every pair $U,V$ of non-empty open subsets of $X$ there is $k\in\N_0$ such that $T^k(U)\cap V\neq\emptyset$, and \emph{mixing} if for every such pair there is $k_0$ with $T^k(U)\cap V\neq\emptyset$ for every $k\geq k_0$. A vector $x\in X$ is a \emph{periodic point} of $T$ if $T^kx=x$ for some $k\in\N$, and $T$ is \emph{hypercyclic} if there is $x\in X$ whose orbit $\textnormal{orb}_T(x)=\{T^kx:k\in\N_0\}$ is dense in $X$. Following \cite{bonet}, we say that $T$ is \emph{chaotic} (in the sense of Devaney) if it is topologically transitive and has a dense set of periodic points. In separable Fr\'echet spaces transitivity and hypercyclicity coincide, but this equivalence does not hold in general.

In order to deal with Li--Yorke chaos and distributional chaos without a metric, the role usually played by a metric is played by the neighborhoods of zero of $X$. For Li--Yorke chaos this was done in \cite{CF-Bull_France}, following Arai \cite{arai2017devaney}, and we recall the definition.

\begin{definition}\label{def:ly}\rm
 Let $T\colon X\to X$ be a continuous linear operator on a Hausdorff topological vector space $X$. A pair $(x,y)$ of distinct points is a \emph{Li--Yorke pair} for $T$ if
\begin{enumerate}
\item[(i)] for every zero-neighborhood $U$ there exists $k\ge0$ such that $T^kx-T^ky\in U$;
\item[(ii)] $T^kx-T^ky$ does not converge to zero as $k\to\infty$.
\end{enumerate}
The operator $T$ is said to be \emph{Li--Yorke chaotic} if it has an uncountable set whose distinct pairs are Li--Yorke pairs. 
\end{definition}
By \cite[Theorem 3.4]{CF-Bull_France}, $T$ is Li--Yorke chaotic if and only if it admits a \emph{semi-irregular vector}, that is, a vector $x$ such that $(x,0)$ is a Li--Yorke pair. This extends to topological vector spaces a characterization obtained in \cite{BBMP2015} for operators on Fr\'echet spaces.

We now introduce distributional chaos for operators on topological vector spaces, which is the main new notion of this paper. Recall that, given a metric space $(M,d)$, a continuous map $f : M \to M$ is said to be {\em distributionally chaotic} if there exist
		an uncountable set $\Gamma \subset M$ and $\varepsilon > 0$ such that each pair $(x,y)$ of distinct points in $\Gamma$
		is a {\em distributionally chaotic pair for $f$}, in the sense that
		\[
		\liminf_{k\to \infty}\frac{\text{card}\left( \{n \in \left\{ 1, \cdots, k \right\} : d(f^n(x),f^n(y)) < \varepsilon\} \right)}{k}=0
		\]
		and
		\[
		\limsup_{k\to \infty}\frac{\text{card}\left( \{n \in \left\{ 1, \cdots, k \right\} : d(f^n(x),f^n(y)) < \tau \} \right)}{k}=1, \ \text{ for all } \tau > 0,
		\]
		where $\text{card}(A)$ denotes the cardinality of the set $A\subset \N.$ We also use $|A|$ to denote the cardinality of a set $A\subseteq\N$. 
        
        This definition depends on the metric $d$, and so it does not make sense, {\it a priori}, for operators on non-metrizable spaces such as $\mathcal H(\C^\N)$. Following the approach of \cite{CF-Bull_France} for Li--Yorke chaos, we replace the balls of $d$ by the neighborhoods of zero of $X$.

For $A\subset\mathbb N$, put
\[
\underline{\operatorname{dens}}(A)=\liminf_{N\to\infty}\frac{|A\cap\{1,\ldots,N\}|}{N},\qquad
\overline{\operatorname{dens}}(A)=\limsup_{N\to\infty}\frac{|A\cap\{1,\ldots,N\}|}{N}.
\]
For $x,y\in X$ and a zero-neighborhood $U$, set
\[
N_T(x,y;U)=\{k\in\mathbb N:T^kx-T^ky\in U\}.
\]

\begin{definition}\label{def:dc}\rm
 Let $T\colon X\to X$ be an operator on a Hausdorff topological vector space $X$. We say that $T$ is \emph{distributionally chaotic} if there exist an uncountable set $\Gamma \subset X$ and a zero-neighborhood $V$ such that each pair $(x,y)$ of distinct points in $\Gamma$ is a {\em distributionally chaotic pair for $T$}, in the sense that
\begin{enumerate}
\item[(i)] $\overline{\operatorname{dens}}\bigl(N_T(x,y;U)\bigr)=1$ for every zero-neighborhood $U$;
\item[(ii)] $\underline{\operatorname{dens}}\bigl(N_T(x,y;V)\bigr)=0$.
\end{enumerate}
In this case, we say that $\Gamma$ is a distributionally scrambled set for $T$.
\end{definition}

\begin{remark}\label{rem:metric}\rm
If $X$ is metrizable and $d$ is a translation-invariant metric inducing its topology, the balls $\{x:d(x,0)<\varepsilon\}$ form a basis of zero-neighborhoods, and Definition~\ref{def:dc} coincides with the usual metric definition of distributional chaos; the same holds for Li--Yorke chaos \cite{CF-Bull_France}.
\end{remark}

The next two results are simple consequences of Definition~\ref{def:dc}. They are versions, for topological vector spaces, of well-known facts for operators on Fr\'echet spaces, and we include their proofs for the sake of completeness.

\begin{proposition}\label{dc_implies_ly}
Let $T\colon X\to X$ be an operator on a Hausdorff topological vector space $X$. If $T$ is distributionally chaotic, then $T$ is Li--Yorke chaotic.
\end{proposition}
\begin{proof}
Let $\Gamma\subset X$ be a distributionally scrambled set for $T$. Fix distinct $x,y\in\Gamma$. For every zero-neighborhood $U$, condition (i) of Definition~\ref{def:dc} implies that $N_T(x,y;U)\neq\emptyset$, that is, there is $k\in\N$ such that $T^kx-T^ky\in U$. Hence $(x,y)$ satisfies condition (i) of Definition~\ref{def:ly}. Now suppose that $T^kx-T^ky\to0$ as $k\to\infty$, and let $V$ be the zero-neighborhood given by condition (ii) of Definition~\ref{def:dc}. Then there is $k_0$ such that $k\in N_T(x,y;V)$ for every $k\geq k_0$, and so $\underline{\operatorname{dens}}\bigl(N_T(x,y;V)\bigr)=1$, which is a contradiction. Hence $(x,y)$ also satisfies condition (ii) of Definition~\ref{def:ly}, and it is a Li--Yorke pair for $T$. Since $x$ and $y$ are arbitrary, $T$ is Li--Yorke chaotic.
\end{proof}

\begin{lemma}\label{irregular}
Let $T\colon X\to X$ be an operator on a Hausdorff topological vector space $X$. Suppose that there are $x\in X$ and a balanced zero-neighborhood $V$ such that
\begin{enumerate}
\item[(a)] $\overline{\operatorname{dens}}\{k\in\N:T^kx\in U\}=1$ for every zero-neighborhood $U$;
\item[(b)] $\underline{\operatorname{dens}}\{k\in\N:T^kx\in rV\}=0$ for every $r>0$.
\end{enumerate}
Then $\{ax:a\in\C\}$ is a distributionally scrambled set for $T$. In particular, $T$ is distributionally chaotic.
\end{lemma}
\begin{proof}
Let $a\neq b$ and put $c=a-b$. For every zero-neighborhood $U$ we have $$N_T(ax,bx;U)=\{k\in\N:T^kx\in c^{-1}U\},$$ and $c^{-1}U$ is a zero-neighborhood, so (a) gives condition (i) of Definition~\ref{def:dc}. Since $V$ is balanced, $c^{-1}V=|c|^{-1}V$, and $$N_T(ax,bx;V)=\{k\in\N:T^kx\in|c|^{-1}V\},$$ item (b) implies condition (ii) of Definition~\ref{def:dc}. Finally, $x\neq0$, since otherwise $\{k\in\N:T^kx\in rV\}=\N$ for every $r>0$, contradicting (b). Hence the set $\{ax:a\in\C\}$ is uncountable, and the proof is complete.
\end{proof}

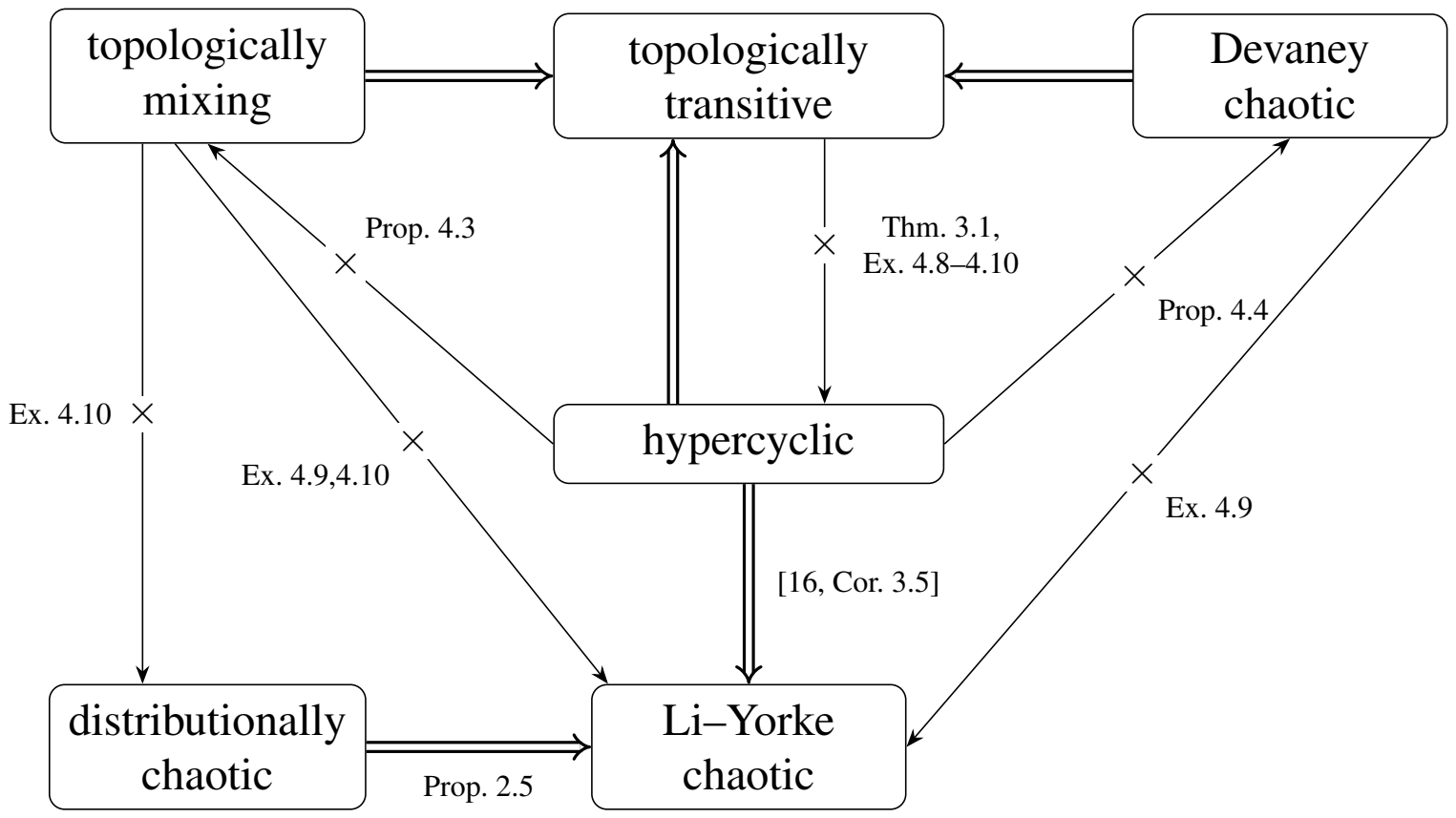
\begin{figure}[!ht]
\centering
\scalebox{0.75}{%
\begin{tikzpicture}[
  box/.style={draw,rounded corners,inner sep=5pt,minimum width=2.9cm,align=center},
  imp/.style={-{Implies},double,double distance=1.6pt,thick},
  nimp/.style={-{Stealth},thin},
  cross/.style={fill=white,inner sep=1pt,font=\small},
  lab/.style={font=\scriptsize,align=center}]
\node[box] (mix) at (0,0) {topologically\\ mixing};
\node[box,minimum width=3.6cm] (tr)  at (5,0) {topologically\\ transitive};
\node[box] (dev) at (10,0) {Devaney\\ chaotic};
\node[box,minimum width=3.6cm] (hc)  at (5,-3.4) {hypercyclic};
\node[box] (dc)  at (0,-6.2) {distributionally\\ chaotic};
\node[box] (ly)  at (5,-6.2) {Li--Yorke\\ chaotic};
\draw[imp] (mix) -- (tr);
\draw[imp] (dev) -- (tr);
\draw[imp] ([xshift=-7mm]hc.north) -- ([xshift=-7mm]tr.south);
\draw[nimp] ([xshift=7mm]tr.south) -- node[cross,pos=0.4]{$\times$} node[lab,right=6pt,pos=0.4]{Thm.~\ref{chaos},\\ Ex.~\ref{ex:directsum}--\ref{ex:phi}} ([xshift=7mm]hc.north);
\draw[nimp] (hc.west) -- node[cross,pos=0.6]{$\times$} node[lab,above right=1pt,pos=0.6]{Prop.~\ref{prop:bfwp_nonmix}} (mix.south);
\draw[nimp] (hc.east) -- node[cross,pos=0.55]{$\times$} node[lab,below right=2pt,pos=0.55]{Prop.~\ref{prop:bfwp_noper}} (dev.south);
\draw[nimp] ([xshift=13mm]dev.south) -- node[cross,pos=0.55]{$\times$} node[lab,below right=2pt,pos=0.55]{Ex.~\ref{ex:bonet}} (ly.east);
\draw[nimp] ([xshift=-3mm]mix.south) -- node[cross,pos=0.55]{$\times$} node[lab, below left=2pt,pos=0.55]{Ex.~\ref{ex:bonet},\ref{ex:phi}} ([xshift=-13mm]ly.north);
\draw[imp] (dc) -- node[lab,below=3pt]{Prop.~\ref{dc_implies_ly}} (ly);
\draw[nimp] ([xshift=-6mm]mix.south) -- node[cross,pos=0.5]{$\times$} node[lab,left=4pt,pos=0.5]{Ex.~\ref{ex:phi}} ([xshift=-6mm]dc.north);
\draw[imp] (hc) -- node[lab,right=3pt]{\cite[Cor.~3.5]{CF-Bull_France}} (ly);
\end{tikzpicture}}
\caption{Implications ($\Rightarrow$) and non-implications ($\times$) between the notions of chaos considered in this paper, for operators on Hausdorff topological vector spaces. Most of these relations are well known; the labels indicate where a proof or an example in the non-metrizable setting can be found, either in \cite{CF-Bull_France} or in this paper. If $X$ is a separable Fr\'echet space, transitivity and hypercyclicity are equivalent by the Birkhoff Transitivity Theorem.}
\label{fig:implications}
\end{figure}

The relations between the notions above, for operators on a Hausdorff topological vector space $X\neq\{0\}$, are summarized in Figure~\ref{fig:implications}. We point out that most of these relations are well known, and the figure is included for the convenience of the reader. Mixing operators and chaotic operators are topologically transitive by definition, and every hypercyclic operator is topologically transitive, since a non-trivial topological vector space has no isolated points. By \cite[Corollary 3.5]{CF-Bull_France}, every hypercyclic operator on a separable topological vector space is Li--Yorke chaotic, and Proposition~\ref{dc_implies_ly} is the counterpart, for topological vector spaces, of the well-known fact that distributional chaos implies Li--Yorke chaos for operators on Fr\'echet spaces. On the other hand, it is well known that hypercyclicity implies neither mixing nor Devaney chaos, even for operators on Banach spaces (see, for instance, \cite{GEP}). In Section~\ref{subsec:bfwp} we show that the hypercyclic operator of Bonet, Frerick, Peris and Wengenroth on a complete non-metrizable space is neither mixing nor chaotic, although it is distributionally chaotic. Finally, the examples of Grosse-Erdmann, Bonet and Peris show that transitivity does not imply hypercyclicity, that Devaney chaos does not imply Li--Yorke chaos, and that mixing does not imply Li--Yorke chaos (see \cite{bonet,CF-Bull_France} and Section~\ref{subsec:others}). The convolution operators of Section~\ref{sec:conv} provide further examples of chaotic operators that are not hypercyclic.

\FloatBarrier
\section{Linear dynamics of convolution operators on $\mathcal{H}(\C^\N)$}\label{sec:conv}
In this section we prove that non-trivial convolution operators on $\mathcal{H}(\C^\N)$ are chaotic and distributionally chaotic.

	\subsection{Chaoticity of convolution operators on $\mathcal{H}(\C^\N)$}
	The main result of this subsection is the following:
	
	\begin{theorem}\label{chaos}
	Every non-trivial convolution operator on $(\mathcal{H}(\C^\N),\tau)$ is chaotic.
	\end{theorem}
	
	In \cite[Theorem 3.3]{CF-Bull_France} it was proved that every non-trivial convolution operator on $\mathcal{H}(\C^\N)$ is mixing, in particular topologically transitive. So, to prove that a non-trivial convolution operator on $\mathcal{H}(\C^\N)$ is chaotic, we only need to show that it has a dense set of periodic points. We need the following result:
	
	\begin{lemma}
	\label{periodic}
		Let $L$ be a convolution operator on $\mathcal{H}(\C^\N)$.
		\begin{enumerate}
			\item[(a)] $L$ is non-trivial if and only if there is $n_0\in\N$ such that $L_n$ is non-trivial, for every $n\geq n_0$.

\item [(b)]  For each $n\in\mathbb{N}$, if $f_n\in \mathcal{H}(\C^n)$ is a periodic point of $L_n$, then $\pi_n^*(f_n)$ is a periodic point of $L$.

\end{enumerate}

	\end{lemma}
	
	\begin{proof}
(a) If $L$ is non-trivial, then by Lemma~\ref{GJD}(c) there are only finitely many $n\in\N$ such that $L_n$ is a scalar multiple of the identity, and the assertion follows. Conversely, if $L_n$ is non-trivial for some $n$, then $L$ is non-trivial by Lemma~\ref{GJD}(c).

(b) If $f_n$ is periodic for $L_n$, choose $k\ge1$ with $L_n^kf_n=f_n$. By Lemma \ref{GJD}(b),
\[
L^k(\pi_n^*f_n)=\pi_n^*(L_n^kf_n)=\pi_n^*f_n.
\]
Hence $\pi_n^*f_n$ is periodic for $L$.
\end{proof}

		\begin{proof}[Proof of Theorem \ref{chaos}.]
		Let $L$ be a non-trivial convolution operator on $\mathcal{H}(\C^\N)$. As said before, we only need to prove that $L$ has a dense set of periodic points. By Lemma \ref{periodic} (a) there exists $n_0\in\N$ such that $L_{n}$ is a non-trivial convolution operator on $ \mathcal{H}(\C^n)$, for each $n\geq n_0$.  By \cite{godefroy}, every non-trivial convolution operator on $\mathcal{H}(\C^n)$ is chaotic. Hence the set $P_n$ of periodic points of  $L_n$ is dense in $\mathcal{H}(\C^n)$, for each $n\geq n_0$.  Then, it follows from Lemma \ref{periodic} (b) that $P=\bigcup_{n=n_0}^\infty\pi_n^*(P_n)$ is a set of periodic points of $L$. Let us prove that $P$ is dense in $\mathcal{H}(\C^\N)$.
		Let $U$ be an open non-empty subset of $(\mathcal{H}(\C^\N),\tau)$. Since
		\[\mathcal{H}(\C^\N)=\bigcup_{n=n_0}^\infty\pi_n^*(\mathcal{H}(\C^n)),\]
there exists $m\geq n_0$ such that $U\cap\pi_m^*(\mathcal{H}(\C^m))\neq\emptyset$.  Thus, $(\pi_m^*)^{-1}(U)$ is a non-empty open subset of $\mathcal{H}(\C^m)$ and,  since $P_m$ is dense in $\mathcal{H}(\C^m)$, there exists $f_m\in P_m$ such that $f_m\in (\pi_m^*)^{-1}(U).$  Hence $\pi_m^*(f_m)\in U$ and so $U\cap P\neq\emptyset$.
	\end{proof}

\begin{remark}\rm
Note that non-trivial convolution operators on  $\mathcal{H}(\C^\N)$ are examples of mixing operators with a dense set of periodic points which are not cyclic or $n$-supercyclic ($n\in\N$) (see \cite{CF-Bull_France}). In particular, they are not hypercyclic. 
\end{remark}
Let $T:X\to X$ be an operator on a Hausdorff topological vector space $X$. Given a zero-neighborhood $U$ in $X$ and two points $x,y\in X$, a finite sequence $x=x_0,x_1,\ldots,x_n=y$, with $n\geq 1$, is called a $U$-{\it chain} for $T$ from $x$ to $y$ if
\[
Tx_i-x_{i+1}\in U\quad\text{for all }i\in\{0,\ldots,n-1\}.
\]
A point $x\in X$ is said to be a {\it chain recurrent point} of $T$ if for every zero-neighborhood $U$ in $X$, there exists a $U$-chain for $T$ from $x$ to itself. The set $\operatorname{CR}(T)$ of all chain recurrent points of $T$ is called the {\it chain recurrent set} of $T$, and $T$ is said to be {\it chain recurrent} if $\operatorname{CR}(T)=X$. 
\begin{proposition}\label{rmkttcc}
Every topologically transitive operator on a Hausdorff topological vector space is chain recurrent.
\end{proposition}
\begin{proof}
    Suppose that $T$ is topologically transitive, and let $x\in X$ and $U$ be a zero-neighborhood. Choose an open zero-neighborhood $W$ such that $W+W\subset U$. By topological transitivity, there exist $y\in Tx-W$ and $n\in\N_0$ such that $T^ny\in x+W$, that is,
\[
Tx-y\in W\quad\text{and}\quad T^ny-x\in W.
\]
If $n\geq1$, then
\[
x,y,Ty,\ldots,T^{n-1}y,x
\]
is a $U$-chain for $T$ from $x$ to itself. If $n=0$, then
\[
Tx-x=(Tx-y)+(y-x)\in W+W\subset U,
\]
and so $x,x$ is a $U$-chain for $T$ from $x$ to itself. Thus, $x\in\operatorname{CR}(T)$ and hence $T$ is chain recurrent.
\end{proof}
Therefore, by Theorem \ref{chaos}, we obtain the following corollary.

\begin{corollary}\label{cor:chain}
    Every non-trivial convolution operator on $(\mathcal{H}(\C^\N),\tau)$ is chain recurrent.
\end{corollary}
Recall that an operator $T:X\to X$ on a locally convex space $X$ is {\it positively topologically expansive} if, for every non-zero vector $x\in X$, the orbit
\[
\{T^n x:n\in\mathbb{N}_0\}
\]
is unbounded in $X$, and that an invertible operator $T$ on $X$ is {\it topologically expansive} if, for every non-zero vector $x\in X$, the set
\[
\{T^n x:n\in\mathbb{Z}\}
\]
is unbounded in $X$ (see \cite[Definition 33]{BCDFP}). Clearly, an operator admitting a non-zero periodic point cannot be (positively) topologically expansive. Hence, we obtain the following corollary.

\begin{corollary}\label{cor:exp}
        No non-trivial convolution operator on $(\mathcal{H}(\C^\N),\tau)$ is positively topologically expansive. 
        \end{corollary}

\subsection{Distributional chaos of convolution operators on $\mathcal{H}(\C^\N)$}
For the main result of this subsection, we need the following lemma, which follows from \cite[Corollary 18]{Nilson0}.

\begin{lemma}\label{finite_dc}
Let $n\in\N$. Then every non-trivial convolution operator on $\mathcal H(\C^n)$ is distributionally chaotic.
\end{lemma}

\begin{theorem}\label{infinite_dc}
Every non-trivial convolution operator on $(\mathcal{H}(\C^\N),\tau)$ is distributionally chaotic.
\end{theorem}
\begin{proof}
Let $L$ be a non-trivial convolution operator on $\mathcal H(\C^\N)$. By Lemma \ref{GJD}(c), we can choose $n\in\N$ such that the associated convolution operator $L_n$ on $\mathcal H(\C^n)$ is non-trivial. By Lemma \ref{finite_dc}, there exist a distributionally scrambled set $\Gamma_n\subset\mathcal H(\C^n)$ for $L_n$ and a zero-neighborhood $V_n$ such that, for all distinct $f_n,g_n\in\Gamma_n$, condition (ii) from Definition \ref{def:dc} holds. Replacing $V_n$ by its interior, we may assume that $V_n$ is open.

Set $\Gamma=\pi_n^*(\Gamma_n)$. We shall prove that $\Gamma$ is a distributionally scrambled set for $L$. First, since $\pi_n^*$ is injective, $\Gamma$ is uncountable. Now, fix two distinct elements $f:=\pi_n^*f_n,g:=\pi_n^*g_n\in\Gamma$. Take a zero-neighborhood $U\subset \mathcal{H}(\C^\N)$. Then, by Lemma \ref{GJD}(b), we obtain 
\begin{align*}
\overline{\operatorname{dens}}N_L(f,g;U)&= \overline{\operatorname{dens}}\left\{ k\in\mathbb N:L^kf-L^kg\in U \right\}\\
&=\overline{\operatorname{dens}}\left\{ k\in\mathbb N:\pi_{n}^*(L^{k}_nf_n-L^{k}_ng_n)\in U \right\}\\
&=\overline{\operatorname{dens}} \left\{k\in\mathbb N: L^{k}_nf_n-L^{k}_ng_n \in (\pi_{n}^*)^{-1}(U)\right\}\\
&=\overline{\operatorname{dens}}N_{L_n}(f_n,g_n;(\pi_{n}^*)^{-1}(U))=1.
\end{align*}
Since the zero-neighborhood $U$ of $\mathcal H(\C^\N)$ and $f,g\in\Gamma$ are arbitrary, condition (i) of Definition \ref{def:dc} holds. On the other hand, since $\pi_n^*$ is a topological isomorphism from $\mathcal{H}(\C^n)$ onto $\pi_n^*(\mathcal{H}(\C^n))$, there exists a zero-neighborhood $V\subset \mathcal{H}(\C^\N)$ such that $\pi_n^*(V_n)=\pi_n^*(\mathcal{H}(\C^n))\cap V$. Then, by applying Lemma \ref{GJD}(b) once again, we obtain
\begin{align*}
\underline{\operatorname{dens}}N_L(f,g;V)&= \underline{\operatorname{dens}}\left\{ k\in\mathbb N:L^kf-L^kg\in V \right\}\\
&=\underline{\operatorname{dens}}\left\{ k\in\mathbb N:\pi_{n}^*(L^{k}_nf_n-L^{k}_ng_n)\in V \right\}\\
&=\underline{\operatorname{dens}} \left\{k\in\mathbb N: L^{k}_nf_n-L^{k}_ng_n \in V_n\right\}\\
&=\underline{\operatorname{dens}}N_{L_n}(f_n,g_n;V_n)=0.
\end{align*}
Since $f,g\in\Gamma$ are arbitrary, condition (ii) of Definition \ref{def:dc} holds. Therefore, $L$ is distributionally chaotic.
\end{proof}
\begin{example}\rm
    For each $j\in\N$, consider the partial differentiation operator $D_j:\mathcal H(\C^\N)\to\mathcal H(\C^\N)$ given by
    \[
    D_jf:=\frac{\partial f}{\partial z_j}\quad\text{for all }f\in\mathcal H(\C^\N).
    \]
    Since $D_j$ is a non-trivial convolution operator on $\mathcal H(\C^\N)$, it follows from Theorems \ref{chaos} and \ref{infinite_dc} that $D_j$ is chaotic and distributionally chaotic for every $j\in\N$.
\end{example}
\section{Further examples and contrasts}\label{sec:examples}
In this section, we study the dynamics of some operators on locally convex spaces that are not Fr\'echet spaces, and that have already appeared in the literature. These examples show that the implications in Figure~\ref{fig:implications} cannot be reversed. A summary of their properties is given in Table~\ref{tab:examples}, at the end of the section. Recall that, by \cite[Corollary 3.5]{CF-Bull_France}, every hypercyclic operator on a separable topological vector space is Li--Yorke chaotic.

\subsection{The hypercyclic operator of Bonet, Frerick, Peris and Wengenroth}\label{subsec:bfwp}
It is well known that every infinite-dimensional separable Fr\'echet space admits a hypercyclic operator \cite{Ansari1997,Bernal1999,BP1998}. Using essentially the same proof, Bonet and Peris \cite{BP1998} showed that countable inductive limits of Banach spaces in which one step is dense also admit hypercyclic operators. The proof depends on the Baire Category Theorem, and it cannot be extended to strict inductive limits of Fr\'echet spaces, such as the space $\mathcal D(\Omega)$ of test functions on an open set $\Omega\subset\mathbb R^N$ for $N\in\N$. Nevertheless, Bonet, Frerick, Peris and Wengenroth \cite[Theorem 4.2]{BFWP2005} constructed a hypercyclic operator on $\mathcal D(\Omega)$. In this subsection, we show that this operator is not mixing and it has no non-zero periodic points, but it is distributionally chaotic. For this purpose, we need to recall the details of the construction.

Let
\[
s=\Bigl\{x=(x_n)_{n\in\N}\in\C^\N:\ \|x\|_t:=\sum_{n=1}^\infty|x_n|n^t<\infty\ \text{for all}\ t\in\N_0\Bigr\}
\]
be the Fr\'echet space of rapidly decreasing sequences, and let $E=\bigoplus_{i\in\N}s$ be the countable direct sum of copies of $s$, endowed with its usual locally convex topology. By results of Valdivia and Vogt, $\mathcal D(\Omega)$ is isomorphic to $E$ (see \cite[p.~262]{BFWP2005}), so it is enough to work on $E$. We denote by $e_{i,j}$ the $j$-th unit vector of the $i$-th copy of $s$, and for $x\in E$ we write $x=\sum_{i,j}x_{i,j}e_{i,j}$ and $x_i=(x_{i,j})_{j\in\N}\in s$. Recall that every $x\in E$ has only finitely many non-zero components $x_i$, and that the seminorms
\[
p(x)=\sum_{i\in\N}c_i\|x_i\|_{t_i},\qquad c_i>0,\ t_i\in\N_0,
\]
form a fundamental system of continuous seminorms on $E$.

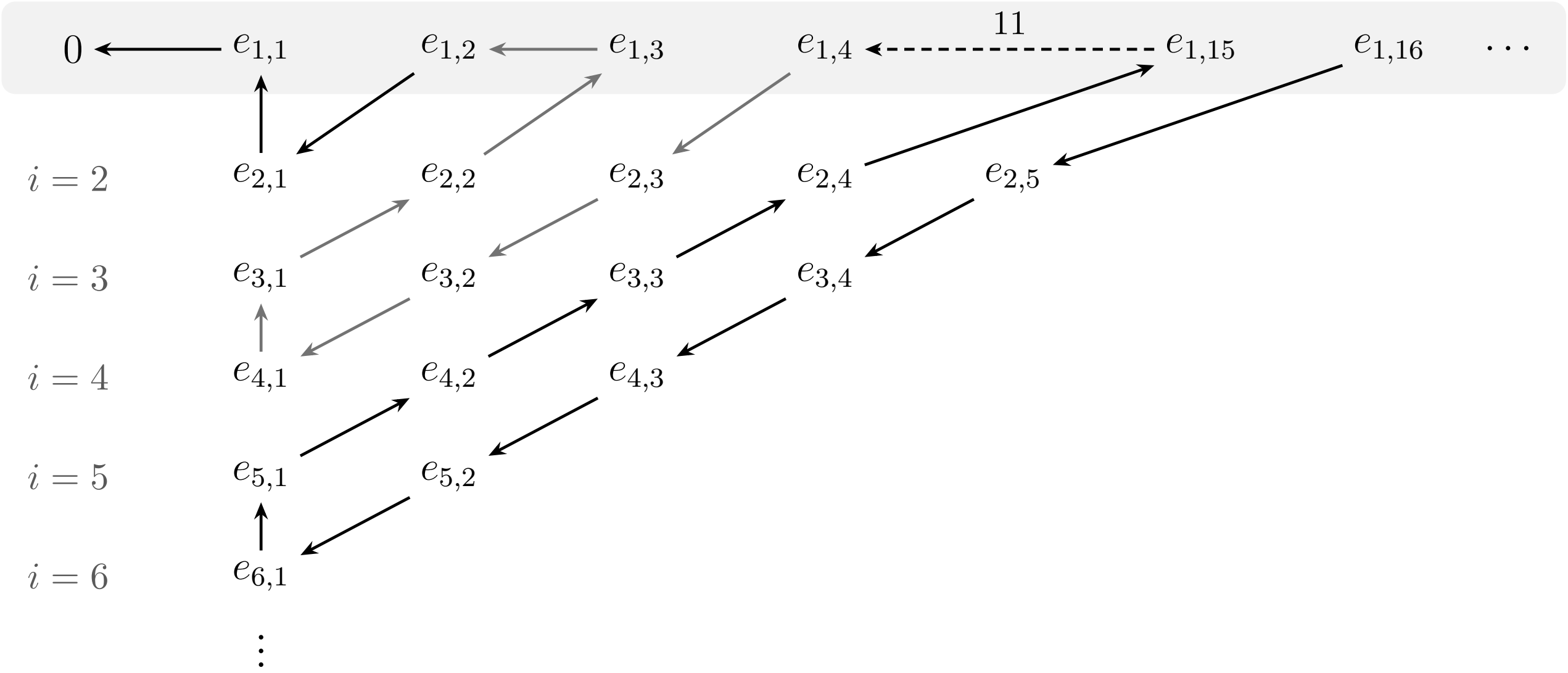
\begin{figure}[htbp]
\centering
\resizebox{.96\linewidth}{!}{%
\begin{tikzpicture}[x=1.93cm,y=-1.02cm,
  vertex/.style={inner sep=2pt,font=\normalsize},
  windarrow/.style={-{Stealth[length=5pt,width=4pt]},line width=.85pt,
    shorten >=1pt,shorten <=1pt},
  first/.style={black},second/.style={black!55},
  third/.style={black}]
  \fill[black!5,rounded corners=4pt] (-.38,-.48) rectangle (7.94,.45);
  \node[vertex] (z) at (0,0) {$0$};
  \foreach \x/\j in {1/1,2/2,3/3,4/4,6/15,7/16}
    \node[vertex] (a\x) at (\x,0) {$e_{1,\j}$};
  \foreach \i/\last in {2/5,3/4,4/3,5/2,6/1}{
    \node[anchor=west,font=\small,text=black!65] at (-.32,\i-.7) {$i=\i$};
    \foreach \j in {1,...,\last}
      \node[vertex] (b\i\j) at (\j,\i-.7) {$e_{\i,\j}$};
  }
  \draw[windarrow,first] (a2) edge (b21) (b21) edge (a1) (a1) edge (z);
  \draw[windarrow,second] (a4) edge (b23) (b23) edge (b32) (b32) edge (b41)
    (b41) edge (b31) (b31) edge (b22) (b22) edge (a3) (a3) edge (a2);
  \draw[windarrow,third] (a7) edge (b25) (b25) edge (b34) (b34) edge (b43)
    (b43) edge (b52) (b52) edge (b61) (b61) edge (b51)
    (b51) edge (b42) (b42) edge (b33) (b33) edge (b24) (b24) edge (a6);
  \draw[windarrow,third,densely dashed] (a6) -- node[above,font=\footnotesize] {$11$} (a4);
  \node at (7.65,0) {$\cdots$};
  \node at (1,5.95) {$\vdots$};
\end{tikzpicture}
}
\caption{The first three windings, starting at $e_{1,2}$, $e_{1,4}$
and $e_{1,16}$, respectively, where $n(1)=1$, $n(2)=3$ and
$n(3)=15$. A solid arrow $u\to v$ means that $Tu=\lambda v$.
The dashed arrow represents the eleven consecutive shifts from
$e_{1,15}$ to $e_{1,4}$, so that
$T^{11}e_{1,15}=\lambda^{11}e_{1,4}$.}
\label{fig:bfpw-windings}
\end{figure}

Let us first explain the construction informally. For the convenience of the reader, we reproduce in Figure~\ref{fig:bfpw-windings} a schematic version of \cite[Figure~1]{BFWP2005}, illustrating the action of our operator on some of the canonical vectors. We arrange the canonical vectors $e_{i,j}$ in an infinite matrix, with $e_{i,j}$ in the $i$-th row and $j$-th column. Given an increasing sequence of positive integers $(n(k))_{k\in\mathbb N}$ (which will be specified in the formal construction), the operator $T$ acts as a weighted shift along the path indicated by the arrows in Figure~\ref{fig:bfpw-windings}: for each $k\geq 2$, starting at $e_{1,n(k)+1}$, the path goes down the antidiagonal $i+j=2k+1$, from $e_{2,2k-1}$ to $e_{2k,1}$, then up the antidiagonal $i+j=2k$, from $e_{2k-1,1}$ to $e_{2,2k-2}$, returns to the first row at $e_{1,n(k)}$, and moves to the left until it reaches $e_{1,n(k-1)+1}$, where the next winding starts. For $k=1$, the path is simply $e_{1,2}\to e_{2,1}\to e_{1,1}\to 0$. Each step along this path corresponds to a multiplication by $\lambda$.

More formally, the construction is as follows. For each $\nu\in\mathbb N$, set
\[
k_\nu:=3^{2^{\nu-1}-1},
\]
and set
\[
n(1):=l(1):=1.
\]
For each $k\geq2$ such that $k\notin\{k_\nu:\nu\in\mathbb N\}$, define
\[
n(k):=n(k-1)+2.
\]
For each $\nu\geq2$, define recursively
\begin{align*}
m(\nu)&:=n(k_\nu-1)+l(\nu-1)+2,\\
l(\nu)&:=m(\nu)+2(k_\nu-1)^2-k_\nu,\\
n(k_\nu)&:=l(\nu)+n(k_\nu-1)+1.
\end{align*}
Simple calculations show that, for every $\nu\geq2$,
\begin{equation}\label{bfwp_ineq}
\begin{gathered}
n(k_\nu-1)\leq3k_\nu, \qquad 2k_\nu\leq m(\nu)\leq4k_\nu,\\
k_\nu^2\leq l(\nu)\leq2k_\nu^2, \qquad n(k_\nu)\leq3k_\nu^2=k_{\nu+1}.
\end{gathered}
\end{equation}
We fix $\lambda>1$ and define
\begin{align*}
&T(e_{1,1}):=0;\\
&T(e_{1,j}):=\lambda e_{1,j-1},\ \text{if}\ n(k)+1<j\leq n(k+1)\ \text{for some}\ k\in\N;\\
&T(e_{1,n(k)+1}):=\lambda e_{2,2k-1},\ \text{for every}\ k\in\N;\\
&T(e_{2,2k}):=\lambda e_{1,n(k+1)},\ \text{for every}\ k\in\N;\\
&T(e_{2k,1}):=\lambda e_{2k-1,1},\ \text{for every}\ k\in\N.
\end{align*}
Finally,
\[
T(e_{i,j}):=\begin{cases}\lambda e_{i-1,j+1}, & \text{if } i+j \text{ is even and } i>2;\\ \lambda e_{i+1,j-1}, & \text{if } i+j \text{ is odd and } i,j>1.\end{cases}
\]
Since $n(k)\leq3k^2$ for every $k$, $T$ has a unique continuous linear extension to $E$, which we still denote by $T$. We point out that the construction of $T$ differs from that in \cite{BFWP2005} only in the choice of the initial condition $l(1)=1$ instead of $l(1)=0$, in order to ensure that the inequality $2k_\nu\leq m(\nu)$ holds also for $\nu=2$. In addition, we give an explicit formula for $(k_\nu)_{\nu\in\N}$. This modification does not affect the proof of \cite[Theorem~4.2]{BFWP2005}, which shows that $T$ has a hypercyclic vector in $s\oplus\bigoplus_{i\geq2}\{0\}$ whose orbit is sequentially dense in $E$. In particular, $T$ is topologically transitive. Hence, by Proposition \ref{rmkttcc}, we obtain that $T$ is chain recurrent.

Since $Te_{1,1}=0$, the orbit of the non-zero vector $e_{1,1}$ is bounded (in fact, the orbit of each canonical vector $e_{i,j}$ is finite; see Remark~\ref{rmk1} below), and it follows that $T$ is not positively topologically expansive. We summarize these facts as follows:
\begin{proposition}\label{prop:bfwp_chain}
    The operator $T$ is chain recurrent and it is not positively topologically expansive.
\end{proposition}

We denote by $\Sigma=\{e_{i,j}:i,j\in\N\}$ the set of canonical vectors. It follows immediately from the definition of $T$ that the map
$$
\sigma:\Sigma\setminus\{e_{1,1}\}\to\Sigma,\qquad
\sigma(e):=\lambda^{-1}Te,
$$
is bijective. Moreover, it is also easy to see that, for every $e\in\Sigma$, there exists a unique $d(e)\in\N_0$ such that $\sigma^{d(e)}(e)=e_{1,1}$ and that the map $d:\Sigma\to\N_0$ is bijective.
\begin{remark}\label{rmk1}\rm
    Notice that, for every $e\in\Sigma$,
$$
T^re=\begin{cases}
\lambda^r\sigma^r(e), & \text{if } 0\leq r\leq d(e),\\
0, & \text{if } r>d(e).
\end{cases}
$$
\end{remark}
\begin{proposition}\label{prop:bfwp_nonmix}
The operator $T$ is hypercyclic, but it is not mixing.
\end{proposition}
\begin{proof}
As observed above, $T$ is hypercyclic by \cite[Theorem~4.2]{BFWP2005}. To show that $T$ is not mixing, consider the non-empty open sets
$$
U:=\left\{x\in E:\sum_{i\in\N}\lambda^{d(e_{i,1})}\|x_i\|_0<1\right\}
\quad\text{and}\quad
V:=\{x\in E:|x_{1,1}|>1\}.
$$
It follows from the definition and injectivity of $d$, together with the linearity and continuity of $T$, that
$$
(T^{d(e_{i,1})}x)_{1,1}=\lambda^{d(e_{i,1})}x_{i,1}
\quad\text{for every }x\in E.
$$
Consequently, for every $x\in U$ and $i\in\N$,
$$
|(T^{d(e_{i,1})}x)_{1,1}|
=\lambda^{d(e_{i,1})}|x_{i,1}|
\leq\lambda^{d(e_{i,1})}\|x_i\|_0<1.
$$
Thus, $T^{d(e_{i,1})}(U)\cap V=\emptyset$ for every $i\in\N$. Since the set $\{d(e_{i,1}):i\in\N\}$ is unbounded, $T$ is not mixing.
\end{proof}

\begin{proposition}\label{prop:bfwp_noper}
The operator $T$ has no non-zero periodic points. In particular, $T$ is not chaotic.
\end{proposition}
\begin{proof}
Suppose that $T^qx=x$ for some $q\in\N$ and $x\in E$. Since the orbit of $x$ is finite and each element of $E$ has only finitely many non-zero components, there exists $i\in\N$ such that $(T^nx)_i=0$ for every $n\in\N_0$. Hence,
$$
(T^{n+d(e_{i,1})}x)_{1,1}
=\lambda^{d(e_{i,1})}(T^nx)_{i,1}=0
\quad\text{for every }n\in\N_0.
$$
By periodicity, $(T^nx)_{1,1}=0$ for every $n\in\N_0$. Consequently, for every $a,b\in\N$,
$$
\lambda^{d(e_{a,b})}x_{a,b}
=(T^{d(e_{a,b})}x)_{1,1}=0.
$$
Thus, $x=0$.
\end{proof}
To prove that $T$ is distributionally chaotic, we shall need the following lemma.
\begin{lemma}\label{lem:winding}
For every $k\in\N$ and $n(k)<j\leq n(k+1)$, we have
$$
d(e_{1,j})=j+2k^2-k-1.
$$
\end{lemma}
\begin{proof}
Fix $k\in\N$ and $n(k)<j\leq n(k+1)$. From $e_{1,j}$ to $e_{1,1}$,
we have the following steps (see Figure~\ref{fig:counting-steps}):
\begin{itemize}
    \item $j-k-1$ horizontal steps along the first row;
    \item $k$ steps from the second row to the first row;
    \item for each $1\leq r\leq k$, $2r-1$ steps from
    $e_{1,n(r)+1}$ to $e_{2r,1}$;
    \item for each $2\leq r\leq k$, $2r-2$ steps from
    $e_{2r,1}$ to $e_{2,2r-2}$.
\end{itemize}
Therefore,
\begin{align*}
d(e_{1,j})
&=j-k-1+k+\sum_{r=1}^k(2r-1)+\sum_{r=2}^k(2r-2)\\
&=j-1+k^2+k(k-1)\\
&=j+2k^2-k-1.
\end{align*}
\end{proof}

\begin{figure}[htbp]
\centering
\resizebox{0.85\linewidth}{!}{%
\begin{tikzpicture}[
  x=1cm, y=1cm,
  every node/.style={inner sep=2.2pt},
  stepofpath/.style={line width=.8pt,-{Stealth[length=5.3pt,width=4.1pt]},
       shorten >=1pt, shorten <=1pt},
  rowstep/.style={stepofpath,firstrow},
  fall/.style={stepofpath,descending},
  rise/.style={stepofpath,ascending},
  tally/.style={line width=.52pt,decorate,decoration={brace,amplitude=3.5pt}},
  total/.style={sloped,above=4pt,inner sep=2pt,font=\small},
  gap/.style={sloped,inner xsep=3pt,inner ysep=1pt,fill=white}]
  \definecolor{descending}{gray}{0}
  \definecolor{ascending}{gray}{0.5}
  \definecolor{firstrow}{gray}{0}
  \definecolor{ink}{gray}{0}
  \definecolor{faint}{gray}{0.4}
  \fill[firstrow!6,rounded corners=4pt] (-.55,-.50) rectangle (17.58,.50);
  \node[firstrow] (end) at (0,0) {$e_{1,1}$};
  \node[firstrow] (two) at (1.70,0) {$e_{1,2}$};
  \node[faint] at (3.16,0) {$\cdots$};
  \node[firstrow] (rleft) at (4.90,0) {$e_{1,n(r)}$};
  \node[firstrow] (rright) at (7.18,0) {$e_{1,n(r)+1}$};
  \node[faint] at (9.28,0) {$\cdots$};
  \node[firstrow] (kleft) at (11.24,0) {$e_{1,n(k)}$};
  \node[firstrow] (kright) at (13.61,0) {$e_{1,n(k)+1}$};
  \node[ink,draw=ink,rounded corners=2pt,fill=white,inner sep=4pt] (start) at (16.99,0) {$e_{1,j}$};
  \draw[rowstep,densely dashed] (start) -- (kright);
  \draw[stepofpath,densely dashed,firstrow] (kleft.west) -- (9.80,0);
  \draw[stepofpath,densely dashed,firstrow] (rleft.west) -- (3.70,0);
  \node[descending] (one) at (0,-1.68) {$e_{2,1}$};
  \draw[fall] (two) -- (one);
  \draw[rowstep] (one) -- (end);
  \node[ascending] (rtop) at (4.90,-1.68) {$e_{2,2r-2}$};
  \node[descending] (rin) at (7.18,-1.68) {$e_{2,2r-1}$};
  \node[faint] at (0,-3.10) {$\vdots$};
  \node[ascending] (rout) at (0,-4.44) {$e_{2r-1,1}$};
  \node[descending] (rbot) at (0,-5.87) {$e_{2r,1}$};
  \draw[fall] (rright) -- (rin);
  \draw[fall] (rin) -- node[gap,pos=.35] {$\cdots$}
    (rbot);
  \draw[rise] (rbot) -- (rout);
  \draw[rise] (rout) -- node[gap,pos=.68] {$\cdots$}
    (rtop);
  \draw[rowstep] (rtop) -- (rleft);
  \node[faint] at (9.28,-1.68) {$\cdots$};
  \node[faint] at (0,-7.22) {$\vdots$};
  \node[ascending] (ktop) at (11.24,-1.68) {$e_{2,2k-2}$};
  \node[descending] (kin) at (13.61,-1.68) {$e_{2,2k-1}$};
  \node[ascending] (kout) at (0,-8.53) {$e_{2k-1,1}$};
  \node[descending] (kbot) at (0,-9.96) {$e_{2k,1}$};
  \draw[fall] (kright) -- (kin);
  \draw[fall] (kin) -- node[gap,pos=.24] {$\cdots$}
    node[gap,pos=.76] {$\cdots$} (kbot);
  \draw[rise] (kbot) -- (kout);
  \draw[rise] (kout) -- node[gap,pos=.22] {$\cdots$}
    node[gap,pos=.78] {$\cdots$} (ktop);
  \draw[rowstep] (ktop) -- (kleft);
  \node[faint] at (3.12,-1.68) {$\cdots$};
  \foreach \a/\b/\val/\cc/\where in {rout/rtop/2r-2/ascending/.5,kout/ktop/2k-2/ascending/.64}{
    \draw[tally,\cc,decoration={brace,amplitude=3.5pt,aspect=\where}] ($(\a.center)+(-.26,.46)$) -- ($(\b.center)+(-.26,.46)$)
        node[total,pos=\where] {$\val$};
  }
  \foreach \a/\b/\val/\cc in {rbot/rin/2r-1/descending,kbot/kin/2k-1/descending}{
    \draw[tally,\cc,decoration={brace,amplitude=3.5pt,mirror}] ($(\a.center)+(.26,-.46)$) -- ($(\b.center)+(.26,-.46)$)
        node[midway,sloped,below=4pt,font=\small] {$\val$};
  }
\end{tikzpicture}%
}
\caption{The path from $e_{1,j}$ to $e_{1,1}$ for $n(k)<j\leq n(k+1)$.
The braces indicate the number of vectors visited on each antidiagonal
outside the first row. Dashed arrows represent consecutive shifts to the left along the first row.}
\label{fig:counting-steps}
\end{figure}
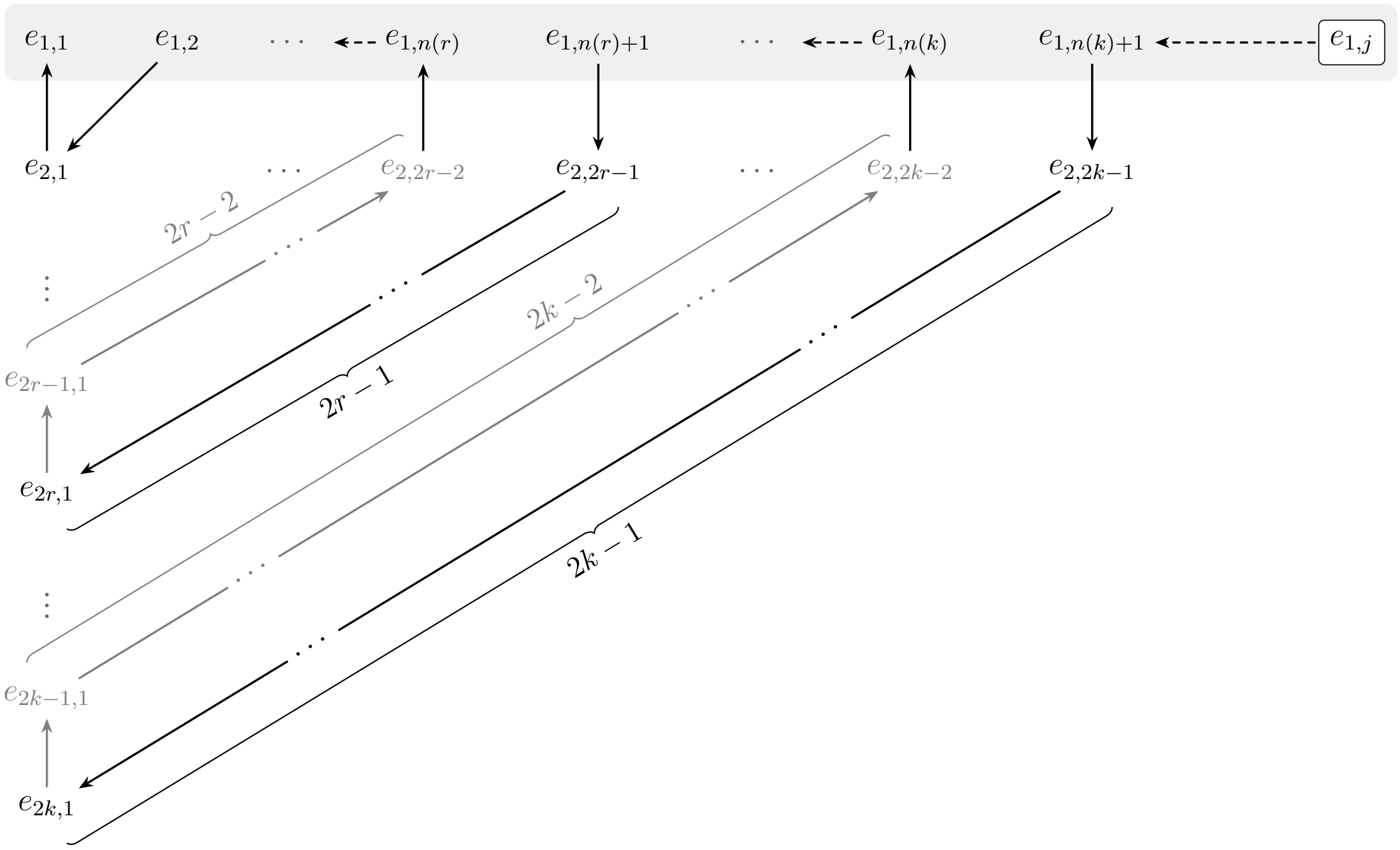
\begin{remark}\label{rmk2}\rm
Since $n(k_\nu)=l(\nu)+n(k_\nu-1)+1$, it follows from
Remark~\ref{rmk1} that, for every $\nu\geq2$,
$$
T^re_{1,n(k_\nu)}=\lambda^re_{1,n(k_\nu)-r}
\quad\text{for all }0\leq r\leq l(\nu).
$$
Moreover, by Lemma~\ref{lem:winding}, the definitions of
$m(\nu)$, $l(\nu)$ and $n(k_\nu)$, and \eqref{bfwp_ineq}, we have, for every $\nu\geq2$,
$$
d(e_{1,n(k_\nu)})=n(k_\nu)+2(k_\nu-1)^2-k_\nu
=2l(\nu)-l(\nu-1)-1<2l(\nu)\leq4k_\nu^2.
$$
\end{remark}
\begin{theorem}\label{thm:bfwp_dc}
The operator $T$ is distributionally chaotic.
\end{theorem}
\begin{proof}
Since $n(k_\nu)\leq3k_\nu^2$ for every $\nu\in\N$, we have
$$
\sum_{\nu=2}^\infty\lambda^{-\nu k_\nu}n(k_\nu)^t
\leq3^t\sum_{j=1}^\infty\lambda^{-j}j^{2t}<\infty
\quad\text{for every }t\in\N_0.
$$
Thus, the vector
$$
x:=\sum_{\nu=2}^\infty\lambda^{-2\nu k_\nu}e_{1,n(k_\nu)}
$$
is well-defined. We shall show that $x$ satisfies the hypotheses of Lemma~\ref{irregular}. Consider $\nu\geq3$ and $2k_\nu\leq k\leq k_\nu^2$. If $2\leq\mu<\nu$, then, by Remark \ref{rmk2} and the definition of $(k_\nu)_{\nu\in\N}$, 
\begin{equation}\label{eqdc1}
    d(e_{1,n(k_\mu)})\leq2l(\mu)\leq4k_\mu^2<2k_\nu\leq k.
\end{equation}
On the other hand, by \eqref{bfwp_ineq}, if $\mu\geq\nu$, then
$k\leq k_\nu^2\leq l(\mu)$. Hence, by Remark \ref{rmk2} and \eqref{eqdc1},
$$
T^kx=\sum_{\mu=\nu}^\infty
\lambda^{k-2\mu k_\mu}e_{1,n(k_\mu)-k}.
$$
Thus, for $2k_\nu\leq k\leq\nu k_\nu$ and every $t\in\N_0$, we have
\begin{equation}\label{eqdc2}
    \|(T^kx)_1\|_t\leq\sum_{\mu=\nu}^\infty\lambda^{k-2\mu k_\mu}n(k_\mu)^t\leq\sum_{\mu=\nu}^\infty\lambda^{-\mu k_\mu}n(k_\mu)^t\longrightarrow0
\end{equation}
as $\nu\to\infty$. Let $U\subset E$ be a zero-neighborhood. Choose a seminorm $p(y)=\sum_{i\in\N}c_i\|y_i\|_{t_i}$ as above such that $\{y\in E:p(y)<1\}\subset U$. Since $T^kx$ belongs to the first copy of $s$, we have $p(T^kx)=c_1\|(T^kx)_1\|_{t_1}$ for $2k_\nu\leq k\leq\nu k_\nu$. Then, by \eqref{eqdc2}, we have 
$$
\{2k_\nu,\ldots,\nu k_\nu\}\subset\{k\in\N:T^kx\in U\}
$$
for all sufficiently large $\nu\in\N$. Consequently,
$$\overline{\operatorname{dens}}\{k\in\N:T^kx\in U\}\geq\limsup_{\nu\to\infty}\frac{|\{1\leq k\leq\nu k_\nu:T^kx\in U\}|}{\nu k_\nu}\geq\lim_{\nu\to\infty}\frac{\nu k_\nu-2k_\nu+1}{\nu k_\nu}=1.$$
Now, consider the balanced zero-neighborhood
$$
V:=\{y\in E:\|y_1\|_0<1\}.
$$
For $3\nu k_\nu\leq k\leq k_\nu^2$, we have
$$
\|(T^kx)_1\|_0\geq\lambda^{k-2\nu k_\nu}\geq\lambda^{\nu k_\nu}\longrightarrow\infty
$$
as $\nu\to\infty$. Fix $r>0$. Then, for all sufficiently large $\nu\in\N$, we have
$$
T^kx\notin rV
\quad\text{whenever }3\nu k_\nu\leq k\leq k_\nu^2.
$$
Hence,
\begin{align*}
\underline{\operatorname{dens}}\{k\in\N:T^kx\in rV\}\leq\liminf_{\nu\to\infty}\frac{|\{1\leq k\leq k_\nu^2:T^kx\in rV\}|}{k_\nu^2}\leq\lim_{\nu\to\infty}\frac{3\nu k_\nu-1}{k_\nu^2}=0.
\end{align*}
By Lemma~\ref{irregular}, $\{ax:a\in\C\}$ is a distributionally
scrambled set for $T$.
\end{proof}

\subsection{The examples of Grosse-Erdmann, Bonet and Peris}\label{subsec:others}
In this subsection, we revisit three classical examples discussed in \cite{CF-Bull_France}. These examples arose primarily from the need to answer questions concerning the relationships among hypercyclicity, topological mixing, and various notions of linear chaos for operators on locally convex spaces.

\begin{example}[Grosse-Erdmann's example]\label{ex:directsum}\rm
Let $T=\lambda B$, $\lambda>1$, where $B$ is the backward shift on $\ell_2=\ell_2(\N_0)$, and consider the operator
\[
S\colon\bigoplus_{n=1}^\infty\ell_2\to\bigoplus_{n=1}^\infty\ell_2,\qquad (x_n)_{n=1}^\infty\mapsto(Tx_n)_{n=1}^\infty
\]
on the countable direct sum of copies of $\ell_2$, endowed with its usual topology. This space is complete, separable and non-metrizable. As observed in \cite[p.~259]{BFWP2005}, this example, due to Grosse-Erdmann (see \cite{bonet}), shows that topological transitivity does not imply hypercyclicity even on complete separable locally convex spaces. Moreover, in \cite[Example~3.2 and Remark~3.8]{CF-Bull_France} the authors showed that $S$ is mixing and Li--Yorke chaotic. In the introduction to the same paper, they also observed, without proof, that $S$ is chaotic. For completeness, we shall give a proof of this fact and then show that $S$ is distributionally chaotic.

First, we show that $S$ has a dense set of periodic points. Let $F$ be the forward shift on $\ell_2$. If $h\in\ell_2$ is supported in $\{0,\ldots,m-1\}$ for some $m\in\N$ and $N>m$, then
\[
P_N(h):=\sum_{r=0}^{\infty}\lambda^{-rN}F^{rN}h
\]
converges in $\ell_2$, $T^NP_N(h)=P_N(h)$ and $P_N(h)\to h$ when $N\to\infty$. Applying this construction, with the same period $N$, to the finitely many non-zero components of a vector whose components are finitely supported, we obtain periodic points of $S$ arbitrarily close to that vector. Since these vectors are dense in $\bigoplus_{n=1}^\infty\ell_2$, the set of periodic points of $S$ is dense. Since $S$ is mixing, $S$ is chaotic.

Let
\[
\begin{array}{rcl}
\iota_1\colon\ell_2 & \longrightarrow & \displaystyle\bigoplus_{n=1}^\infty\ell_2\\
x & \longmapsto & (x,0,0,\ldots)
\end{array}
\qquad\text{and}\qquad
\begin{array}{rcl}
p_1\colon\displaystyle\bigoplus_{n=1}^\infty\ell_2 & \longrightarrow & \ell_2\\
(x_1,x_2,x_3,\ldots) & \longmapsto & x_1
\end{array}
\]
be the canonical inclusion into and the canonical projection onto the first component, respectively. Then $S\circ\iota_1=\iota_1\circ T$ and $p_1\circ\iota_1=Id_{\ell_2}$. Since $\lambda>1$, the operator $T$ is distributionally chaotic on $\ell_2$ (see \cite[Corollary 27]{Nilson0}). Let $\Gamma\subset\ell_2$ be a distributionally scrambled set for $T$. Arguing as in the proof of Theorem~\ref{infinite_dc}, with $\iota_1$ in place of $\pi_n^*$ (note that $\iota_1$ is a topological isomorphism onto its image, since $p_1\circ\iota_1=Id_{\ell_2}$), we conclude that $\iota_1(\Gamma)$ is a distributionally scrambled set for $S$. Thus, $S$ is distributionally chaotic.

Finally, we observe that $S$ is chain recurrent and is not positively topologically expansive. Indeed, since $S$ is topologically transitive, its chain recurrence follows from Proposition~\ref{rmkttcc}. On the other hand, since
\[
S^n(e_0,0,0,\ldots)=(0,0,\ldots)\quad\text{for all }n\in\N,
\]
it follows that the orbit of $(e_0,0,0,\ldots)$ is bounded and hence $S$ is not positively topologically expansive.
\end{example}
It is well known that every chaotic operator on a Fr\'echet space is Li--Yorke chaotic. The following example shows that, in the absence of completeness, this implication may fail even for operators on separable normed spaces.
\begin{example}[Bonet's example]\label{ex:bonet}\rm
Let $T=\lambda B$, $\lambda>1$, be as in Example~\ref{ex:directsum}, let $P$ be its set of periodic points and let $E$ be the linear span of $\{e_i:i\in\N_0\}\cup P$, endowed with the norm of $\ell_2$. In \cite[p.~254, Example 1]{bonet}, Bonet showed that $T\colon E\to E$ is mixing, and hence chain recurrent (Proposition~\ref{rmkttcc}), and has a dense set of periodic points, so it is chaotic, but it is not hypercyclic and it is not positively topologically expansive, since every element of $E$ has a finite orbit. For the same reason, $T$ has no semi-irregular vectors, and so it is not Li--Yorke chaotic \cite[Theorem 3.4]{CF-Bull_France}. By Proposition~\ref{dc_implies_ly}, $T$ is not distributionally chaotic. 
\end{example}

\begin{example}[Peris' example]\label{ex:phi}\rm
Consider
\[
\varphi=\{(x_n)\in\C^\N:\ \text{there is some } m\in\N \text{ such that } x_n=0 \text{ for all } n>m\}
\]
endowed with its natural locally convex topology, which is the strongest one that can be defined on it. With this topology, $\varphi$ is a complete non-metrizable locally convex space, and it admits no hypercyclic operator (see \cite[Proposition~6]{BP1998}). Consider the operator $T=I+B$ on $\varphi$, where $I$ is the identity operator and $B$ is the backward shift on $\varphi$. Then, by \cite[Example 12.17]{GEP}, $T$ is mixing and hence chain recurrent (Proposition~\ref{rmkttcc}). This example was communicated by Peris to the authors of \cite{CF-Bull_France}, where it is shown that $T$ is not Li--Yorke chaotic. In fact, if $x=(x_1,\ldots,x_{k_0},0,0,\ldots)\in\varphi$ with $x_{k_0}\neq0$, then the $k_0$-th coordinate of $T^nx$ is $x_{k_0}$ for every $n\in\N_0$, so $x$ is not semi-irregular \cite[Remark 3.8]{CF-Bull_France}. In particular, $T$ is not distributionally chaotic, by Proposition~\ref{dc_implies_ly}.

Moreover, a similar argument shows that $T$ is not chaotic. Indeed, we have 
$$(T^nx)_{k_0-1}=x_{k_0-1}+nx_{k_0}\neq x_{k_0-1}\quad \text{for every }n\in\N.$$
 Thus, $x$ is a periodic point of $T$ if and only if $k_0=1$. Hence, the set of periodic points of $T$ coincides with $\ker B=\C e_1$, where $e_1=(1,0,0,\ldots)$, which is not dense in $\varphi$. Finally, since $T$ admits non-zero periodic points, it is not positively topologically expansive.
\end{example}

We summarize the behavior of the operators considered in this paper in Table~\ref{tab:examples}. Moreover, all of them are chain recurrent, since they are topologically transitive (Proposition~\ref{rmkttcc}), and none of them is positively topologically expansive.

\begin{table}[ht]
\centering
\small
\begin{tabular}{@{}lcccccc@{}}
\toprule
Operator & hypercyclic & transitive & mixing & chaotic & Li--Yorke & distributional \\
\midrule
Convolution on $\mathcal H(\C^\N)$ (Section~\ref{sec:conv}) & $\times$ & $\checkmark$ & $\checkmark$ & $\checkmark$ & $\checkmark$ & $\checkmark$ \\
$T$ on $\bigoplus_{i}s\cong\mathcal D(\Omega)$ (Section~\ref{subsec:bfwp}) & $\checkmark$ & $\checkmark$ & $\times$ & $\times$ & $\checkmark$ & $\checkmark$ \\
$S$ on $\bigoplus_n\ell_2$ (Example~\ref{ex:directsum}) & $\times$ & $\checkmark$ & $\checkmark$ & $\checkmark$ & $\checkmark$ & $\checkmark$ \\
$\lambda B$ on $E\subset\ell_2$ (Example~\ref{ex:bonet}) & $\times$ & $\checkmark$ & $\checkmark$ & $\checkmark$ & $\times$ & $\times$ \\
$I+B$ on $\varphi$ (Example~\ref{ex:phi}) & $\times$ & $\checkmark$ & $\checkmark$ & $\times$ & $\times$ & $\times$ \\
\bottomrule
\end{tabular}
\caption{Dynamical properties of the operators considered in this paper.}
\label{tab:examples}
\end{table}

\section*{Declaration of generative AI use}
During the preparation of this manuscript, the authors used ChatGPT (OpenAI) and Claude (Anthropic) as assistants. Their use in the mathematical content was restricted to Subsection~\ref{subsec:bfwp}, where they assisted in developing and checking the proofs of the results presented there. They were also used to assist in writing the TikZ code of the figures. The results and proofs in the remaining sections and subsections were developed by the authors. The authors reviewed and verified all the content and take full responsibility for this manuscript.

	\bigskip
	
	\noindent Vin\'{\i}cius V. F\'{a}varo: \newline Instituto de Matem\'atica e Estatística,
	Universidade Federal de Uberl\^andia, Uberl\^andia - MG, CEP 38400-902,
	Brazil, \newline email: vvfavaro@ufu.br
	
	\bigskip
	
	\noindent Blas M. Caraballo:\newline Escuela Superior de Administración Pública - ESAP, 111321, Cartagena,
Bolívar, Colombia, \newline email: mbcaraballo07@gmail.com 

\bigskip

\noindent João V. A. Pinto:\newline Departamento de Matemática Aplicada, Instituto de Matemática, Universidade Federal do Rio de Janeiro, Rio de Janeiro - RJ, CEP 21941-901, Brazil,
\newline email: pinto.j.v.a@gmail.com

\end{document}